\documentclass{article}
\usepackage[%
journal=AdM,    
lang=british,   
]{ems-journal}

\theoremstyle{plain}
\newtheorem{theorem}{Theorem}[section]
\newtheorem{lemma}[theorem]{Lemma}
\newtheorem{proposition}[theorem]{Proposition}

\theoremstyle{definition}
\newtheorem{remark}[theorem]{Remark}

\newcommand{\R}{\mathbb R}
\newcommand{\Om}{\Omega}
\newcommand{\dd}{\,dx}
\newcommand{\dmu}{\,d\mu_s(x,y)}
\DeclareMathOperator{\diver}{div}

\numberwithin{equation}{section}

\begin{document}

\title{Isolation of the first eigenvalue of the local and fractional
vectorial $p$-Laplacians}
\titlemark{Isolation of the first eigenvalue}


%

\emsauthor{1}{
	\givenname{Oleksandr}
	\surname{Volkov}
	\mrid{1727872}
	\zblid{volkov.oleksandr}
	\orcid{0009-0004-0247-9921}}{O.~Volkov}
    
\emsauthor{2}{
	\givenname{Nataliia}
	\surname{Voinalovych}
	\mrid{1727885}
	\zblid{voinalovych.nataliia}
	\orcid{0000-0002-0523-7889}}{N.~Voinalovych}

\Emsaffil{1}{
	\department{Department of Statistics}
	\organisation{University of California, Berkeley}
	\rorid{01an7q238}
	\address{3150 Gateway Building}
	\zip{94720}
	\city{Berkeley}
	\country{United States}
	\affemail{oleksandr\_volkov@berkeley.edu}}
    
\Emsaffil{2}{
	\department{Department of Mathematics}
	\organisation{Volodymyr Vynnychenko Central Ukrainian State University}
	\rorid{000psgr90}
	\address{st. Shevchenko 1}
	\zip{25006}
	\city{Kropyvnytskyi}
	\country{Ukraine}
	\affemail{n.m.voinalovych@cuspu.edu.ua}}

\classification[35J92, 35R11]{35P30}


\begin{abstract}
We prove isolation of the first Dirichlet eigenvalue in the full
weak spectrum of the local vectorial $p$-Laplacian with the full
gradient and the integral fractional vectorial $p$-Laplacian
on arbitrary nonempty bounded open sets.
Connectedness is required only in the local case,
and no boundary regularity is assumed.
The results hold for all $1<p<\infty$, all $0<s<1$ in the
fractional case, and each fixed finite dimension of the target space.
The local result answers a question posed by
Hynd, Kawohl and Lindqvist
[Arch. Math. 121 (2023), 745--755].
The proof uses an angular rigidity estimate:
for weak eigenfunctions with bounded eigenvalues,
sufficiently small measure of the angular deviation set
forces exact scalarisation.
We also obtain quantitative angular separation of eigenfunctions
corresponding to higher eigenvalues, with constants independent
of the target dimension.
\end{abstract}

\maketitle


\section{Introduction}

The first Dirichlet eigenvalue is the minimum of the corresponding
Rayleigh quotient. Its isolation means that an interval immediately
above this minimum contains no other weak eigenvalues.
The classification of minimisers describes eigenfunctions at the
minimum level but does not by itself rule out accumulation of higher
eigenvalues there. In the vectorial setting, variation in the direction
of an eigenfunction introduces an additional difficulty.

For the local vectorial $p$-Laplacian with the full gradient,
Brock and Man\'asevich~\cite{BM} proved that, on a connected domain,
all minimisers have the form $u=c\omega$, where $c$ is a constant
vector and $\omega$ is a scalar minimiser.
Hynd, Kawohl and Lindqvist~\cite{HKL} gave a shorter proof
and obtained the corresponding classification for the integral
fractional energy.

In the scalar case, the first eigenvalue of the local $p$-Laplacian
is isolated on every nonempty bounded connected open set~\cite{Lind}.
Brasco and Parini~\cite{BP} proved the fractional analogue without
assuming connectedness, working with the closure of
$C_c^\infty(\Om)$ in $W^{s,p}(\R^n)$.
In an abstract setting, Idogawa and \^{O}tani~\cite{IO}
prove simplicity of the first eigenvalue and show, under additional
assumptions, that every positive eigenfunction corresponds to it.

We prove that the first eigenvalue is isolated in the full weak
spectrum of the local and integral fractional vectorial
$p$-Laplacians for $1<p<\infty$.
No boundary regularity is assumed, and connectedness is required
only in the local case.

Let $\Om\subset\R^n$ be a nonempty bounded open set,
$1<p<\infty$ and $1\leq N<\infty$.
We consider the two energy spaces
\begin{align*}
 V_{\mathrm{loc}}
   &=W^{1,p}_0(\Om;\R^N), \quad
 V_s
   =\{u\in W^{s,p}(\R^n;\R^N)\mid
          u=0\text{ a.e. on }\R^n\setminus\Om\},
 \quad 0<s<1.
\end{align*}
We assume that $\Om$ is connected only for the local result.
The local gradient is equipped with the Frobenius norm.
Set
\begin{align*}
 d\mu_s(x,y)
   &=\frac{dx\,dy}{|x-y|^{n+sp}},\qquad
 \mathcal E_{\mathrm{loc}}(u)
   =\int_\Om|Du|^p\dd,\\
 \mathcal E_s(u)
   &=[u]_{s,p}^p
     =\iint_{\R^n\times\R^n}|u(x)-u(y)|^p\dmu.
\end{align*}
We write $\lVert\cdot\rVert_p$ for the norm in $L^p(\Om)$.

For $a\in\{\mathrm{loc},s\}$, a nonzero function $u\in V_a$
is called a weak eigenfunction with eigenvalue $\Lambda$ if
\begin{equation}\label{eq:weak}
 \mathcal B_a(u,\varphi)
   =\Lambda\int_\Om|u|^{p-2}u\cdot\varphi\dd
   \qquad(\varphi\in V_a),
\end{equation}
where
\begin{align*}
 \mathcal B_{\mathrm{loc}}(u,\varphi)
   &=\int_\Om|Du|^{p-2}Du:D\varphi\dd,\\
 \mathcal B_s(u,\varphi)
   &=\iint_{\R^n\times\R^n}
      |u(x)-u(y)|^{p-2}(u(x)-u(y)){}\cdot(\varphi(x)-\varphi(y))\dmu.
\end{align*}
Both fluxes are defined to be zero at the origin.
The fractional operator is normalised so that testing with $u$
gives $\mathcal E_a(u)=\Lambda\lVert u\rVert_p^p$.

Let $V_a^{\mathrm{sc}}$ denote the corresponding space for $N=1$;
we use the same notation for the scalar energies.
Define
\[
 \lambda_a
   =\inf_{v\in V_a^{\mathrm{sc}}\setminus\{0\}}
        \frac{\mathcal E_a(v)}{\lVert v\rVert_p^p}.
\]
The inequalities
\(
 \bigl|D|u|\bigr|\leq|Du|,
\)
\(
 \bigl||u(x)|-|u(y)|\bigr|\leq|u(x)-u(y)|
\)
and the test functions $ev$, $|e|=1$, show that $\lambda_a$
is also the vectorial minimum.
In particular, every weak eigenvalue is at least $\lambda_a>0$.

\begin{theorem}\label{thm:gap}
For each fixed finite $N$, the following assertions hold.
\begin{enumerate}
\item If $\Om$ is connected, there exists
$\delta_{\mathrm{loc}}=\delta_{\mathrm{loc}}(\Om,p,N)>0$
such that the local problem has no eigenvalues in
$(\lambda_{\mathrm{loc}},
  \lambda_{\mathrm{loc}}+\delta_{\mathrm{loc}})$.
\item For every $0<s<1$, there exists
$\delta_s=\delta_s(\Om,s,p,N)>0$
such that the fractional problem has no eigenvalues in
$(\lambda_s,\lambda_s+\delta_s)$,
without any connectedness assumption.
\end{enumerate}
Both assertions apply to all weak eigenfunctions satisfying
\eqref{eq:weak}.
\end{theorem}

In particular, the local part of Theorem~\ref{thm:gap}
gives an affirmative answer to the spectral gap question
posed in the introduction to~\cite{HKL}.
The fractional result for the closure of
$C_c^\infty(\Om;\R^N)$ in $W^{s,p}(\R^n;\R^N)$
is given in Remark~\ref{rem:closure}.

The key step is an angular rigidity estimate:
for weak eigenfunctions with bounded eigenvalue,
sufficient smallness of the measure of the angular deviation set
implies exact scalarisation.
Together with compactness and the known classification of
minimisers, this estimate rules out accumulation of higher
eigenvalues at the first one.

As a consequence, we obtain quantitative angular separation
of eigenfunctions corresponding to higher eigenvalues,
with constants independent of the dimension of the target space.
Isolation in Theorem~\ref{thm:gap} is established
for each fixed finite $N$.

\section{Common scalar tools and maps in the target space}

For each scalar space, fix $\chi_a>1$ and $S_a<\infty$ such that
\begin{equation}\label{eq:sob}
 \lVert z\rVert_{p\chi_a}\leq S_a\mathcal E_a(z)^{1/p},
 \qquad z\in V_a^{\mathrm{sc}},
 \qquad \nu_a=1-\chi_a^{-1}>0.
\end{equation}
Zero extension to a fixed ball containing $\Om$ yields these
estimates and compactness in $L^p$ without boundary regularity.
We choose $\chi_{\mathrm{loc}}=n/(n-p)$ when $p<n$
and $\chi_s=n/(n-sp)$ when $sp<n$.
In the remaining cases, one may take, for example, $\chi_a=2$,
combining the embedding with Poincaré's inequality.
For fractional embeddings, see~\cite{DPV}.

Every globally Lipschitz map $H$ in the target space with $H(0)=0$
preserves $V_s$.
It also preserves $V_{\mathrm{loc}}$: approximate elements of this
space by smooth compactly supported maps, bound the Sobolev norms
of their compositions with $H$, and use $L^p$ convergence and
weak closedness.

We recall the scalar arguments to keep the domain assumptions explicit.
For eigenvalue identification, see~\cite{KL,FP}; for the fractional
minimum principle, see~\cite{BP,DPQ}.

\begin{lemma}[Local positivity via a logarithmic estimate]\label{lem:log}
Let $D$ be a connected open set, and let $\beta$ be measurable
with $0<\beta_0\leq\beta\leq\beta_1<\infty$.
If a nonzero nonnegative function
$w\in W^{1,p}_{\mathrm{loc}}(D)$ satisfies
$-\diver(\beta|Dw|^{p-2}Dw)\geq0$ weakly,
then $w>0$ almost everywhere and
$Dw/w\in L^p_{\mathrm{loc}}(D)$.
\end{lemma}
\begin{proof}
For $0\leq\zeta\in C_c^\infty(D)$, use the admissible nonnegative
test function $\zeta^p/(w+\varepsilon)^{p-1}$.
By density, the weak inequality extends to this compactly
supported Sobolev function.
Differentiation and Young's inequality give
\[
 \int_D\zeta^p|D\log(w+\varepsilon)|^p\dd
 \leq C(p,\beta_0,\beta_1)\int_D|D\zeta|^p\dd.
\]
On a ball $B\Subset D$ where $\zeta=1$, Poincaré's inequality
gives a bound, uniform in $\varepsilon$, for
\[
 \int_B\int_B
 \bigl|\log(w(x)+\varepsilon)-\log(w(y)+\varepsilon)\bigr|^p
 \,dx\,dy.
\]
If both $\{w=0\}\cap B$ and $\{w\geq d\}\cap B$ had positive
measure for some $d>0$, this integral would tend to infinity
as $\varepsilon\downarrow0$.
Thus, on each interior ball, either $w=0$ almost everywhere
or $w>0$ almost everywhere.
Starting from a ball on which $w$ is nonzero, chains of
overlapping balls yield positivity throughout $D$.
Fatou's lemma applied to the logarithmic estimate gives
$Dw/w\in L^p_{\mathrm{loc}}(D)$.
\end{proof}

\begin{lemma}[Positivity in the fractional case]\label{lem:frac-positive}
Every nonzero nonnegative scalar weak eigenfunction in
$V_s^{\mathrm{sc}}$ is positive almost everywhere in $\Om$,
even when $\Om$ is disconnected.
\end{lemma}
\begin{proof}
Let $r$ be such a scalar eigenfunction, with eigenvalue $\Lambda$.
For $0\leq\zeta\in C_c^\infty(\Om)$, test with
$\varphi_\varepsilon=\zeta T_\varepsilon(r)$,
where $T_\varepsilon(t)=\varepsilon/(t+\varepsilon)$ for $t\geq0$.
The modulus of its increments is bounded by
\[
 |\zeta(x)-\zeta(y)|
 +\frac{\lVert\zeta\rVert_\infty}{\varepsilon}
       |r(x)-r(y)|,
\]
so $\varphi_\varepsilon\in V_s^{\mathrm{sc}}$.
The integrand $g_\varepsilon$ on the left of \eqref{eq:weak},
with the kernel omitted, satisfies
\[
 g_\varepsilon\leq
 |r(x)-r(y)|^{p-1}|\zeta(x)-\zeta(y)|=:G(x,y),
 \qquad G\in L^1(d\mu_s).
\]
This follows from the monotonicity of $T_\varepsilon$ by
decomposing the difference of the test function using its value
at the larger of $r(x)$ and $r(y)$.
The right side tends to zero by dominated convergence.
Let $g_0=\lim_{\varepsilon\downarrow0}g_\varepsilon$.
Fatou's lemma applied to $G-g_\varepsilon\geq0$ yields
$0\leq\iint g_0\dmu$.
However, $g_0\leq0$.
It vanishes when both values of $r$ are positive or both are zero,
and equals $-r(y)^{p-1}\zeta(x)$ when $r(x)=0<r(y)$;
the reverse case is symmetric.
Positivity of the kernel and $r\not\equiv0$ make this integral
strictly negative, possibly equal to $-\infty$, if
$\{r=0\}\cap\{\zeta>0\}$ has positive measure.
A countable family of interior cutoff functions proves the claim.
\end{proof}

\begin{lemma}[Identification of the scalar eigenvalue]\label{lem:scalar}
In either problem, every nonzero nonnegative scalar weak
eigenfunction has eigenvalue $\lambda_a$;
in the local case, $\Om$ is assumed connected.
\end{lemma}
\begin{proof}
Let $r$ be such a scalar eigenfunction, with eigenvalue $\Lambda$.
Positivity follows from Lemma~\ref{lem:log} with $\beta=1$
in the local case and from Lemma~\ref{lem:frac-positive}
in the fractional case.
By compactness, a normalised nonnegative scalar minimiser
$\omega$ exists.
For $R,\varepsilon>0$, set $\omega_R=\min\{\omega,R\}$
and define on $\R^2$
\[
 P_{R,\varepsilon}(s,t)
 =\frac{\min\{s_+,R\}^{p}}{(t_++\varepsilon)^{p-1}},
 \qquad s_+=\max\{s,0\}.
\]
This is a product of bounded Lipschitz functions, so
$P_{R,\varepsilon}$ is globally Lipschitz and vanishes at the origin.
Thus
\[
 \varphi_{R,\varepsilon}
 =P_{R,\varepsilon}(\omega,r)
 =\frac{\omega_R^p}{(r+\varepsilon)^{p-1}}
\]
belongs to the corresponding scalar energy space and is an
admissible test function.
The local Picone inequality~\cite[Proposition~2.9]{BF},
which in this case follows directly from Young's inequality,
reads
\[
 |Dr|^{p-2}Dr\cdot
 D\biggl(\frac{\omega_R^p}{(r+\varepsilon)^{p-1}}\biggr)
 \leq |D\omega_R|^p.
\]
For the fractional problem, we use the discrete Picone
inequality~\cite[Proposition~4.2]{BF}
\[
 |a-b|^{p-2}(a-b)
 \biggl(\frac{c^p}{a^{p-1}}-\frac{d^p}{b^{p-1}}\biggr)
 \leq |c-d|^p,
 \qquad a,b>0,\quad c,d\geq0.
\]
If $b>a$, interchange the arguments.
Apply the inequality with $a=r(x)+\varepsilon$,
$b=r(y)+\varepsilon$, $c=\omega_R(x)$ and $d=\omega_R(y)$,
including pairs with points outside $\Om$.
In both cases, testing the eigenfunction equation gives
\[
 \Lambda\int_\Om\omega_R^p
       \biggl(\frac{r}{r+\varepsilon}\biggr)^{p-1}\dd
 \leq\mathcal E_a(\omega_R)
 \leq\mathcal E_a(\omega)=\lambda_a.
\]
Letting $\varepsilon\downarrow0$ and then $R\to\infty$ yields
$\Lambda\leq\lambda_a$.
The Rayleigh inequality gives equality.
\end{proof}

Fix a unit vector $e$ and set $r=|u|$, $U=\{r>0\}$,
$\sigma=u/r$ on $U$ and $\theta=e\cdot\sigma$.
Set $A_c(e)=\{u\ne0\mid\theta<c\}$ and define
\begin{align*}
 F_e(Z)
   &=|Z|e-\frac{(e\cdot Z)Z}{|Z|},  \qquad 
 \Psi_b(Z)
   =\tfrac12(b|Z|-e\cdot Z)_+^2,
 \qquad b=\tfrac12.
\end{align*}
Set $F_e(0)=0$.
Choose a nonincreasing $C^1$ function $\eta:[-1,1]\to[0,1]$
equal to one on $[-1,1/2]$ and zero on $[3/4,1]$,
with $|\eta'|\leq L=6$.
For example, on the transition interval one may take
$1-3t^2+2t^3$, where $t=4(\theta-1/2)$.
Set $m=\max\{2,p\}$ and $\alpha=m/p$, and define
\begin{equation}\label{eq:maps}
 \Phi(Z)=Z\eta(e\cdot Z/|Z|)^m,\quad
 Z_e(Z)=|Z|\eta(e\cdot Z/|Z|)^\alpha.
\end{equation}
Both maps are defined to be zero at the origin.
All four maps $F_e$, $\nabla\Psi_b$, $\Phi$ and $Z_e$
are globally Lipschitz, with constants depending only on $p$.
They are homogeneous of degree one and have uniformly bounded
derivatives on their regions of smoothness:
the radial factor compensates for the angular derivative
of order $|Z|^{-1}$, while $m\geq2$ and $\alpha\geq1$
control the powers at $\eta=0$.
Continuity across the boundaries of these regions and integration
along line segments yield the global estimate.

\section{Local angular estimate}

On $U$, define
\begin{align*}
 T&=Du-\sigma\otimes Dr,\quad
 |T|^2=|Du|^2-|Dr|^2, \quad
 k&=|Du|^{p-2}|T|^2,\quad
 K=\int_\Om k\dd.
\end{align*}
Set $T=k=0$ on $\{u=0\}$ and $k=0$ when $Du=0$.
The gradients of all components vanish almost everywhere
on $\{u=0\}$.
The chain rule for polar compositions gives
$\sigma\cdot T_i=0$ and $|T|\leq|Du|$, hence
$0\leq k\leq|Du|^p$.
We assume neither Sobolev regularity of the quotient $\sigma$
itself nor openness of $U$.
For $p<2$, we use only weighted products as a whole,
setting them to zero when $Du=0$.

\begin{lemma}[Local angular identities]\label{lem:local-id}
Every local weak eigenfunction satisfies
\begin{equation}\label{eq:local-id}
 \int_U\theta k\dd=0,\qquad
 K\leq90\Lambda\int_{A_{1/2}(e)}r^p\dd.
\end{equation}
\end{lemma}
\begin{proof}
Test with $F_e(u)$.
The integrand on the right vanishes, and the chain rule gives
$Du:D(F_e(u))=-\theta|T|^2$ on $U$,
proving the first identity.
Let $f=(br-e\cdot u)^+$ and test with $\nabla\Psi_b(u)$.
On $\{f>0\}$, the Hessian in the target space is
\[
 (b\sigma-e)\otimes(b\sigma-e)
 +\frac{bf}{r}(I-\sigma\otimes\sigma).
\]
Therefore
\begin{equation}\label{eq:local-cone}
 \int_\Om|Du|^{p-2}|Df|^2\dd
 +\int_U\frac{bf}{r}k\dd
 =\Lambda\int_\Om r^{p-2}f^2\dd.
\end{equation}
The chain rule remains valid on $\{f=0\}$.
All terms are integrable, since $|Df|\leq(3/2)|Du|$
and $f/r\leq3/2$ on $U$.
The product on the right is defined to be zero when $r=0$.
For $B=\{r>0\mid\theta<1/4\}$, the first identity gives
$\int_B k\dd\geq K/5$.
On $B$, we have $bf/r\geq1/8$.
Dropping the first, nonnegative term in \eqref{eq:local-cone}
yields 
$K/40\leq(9/4)\Lambda\int_{A_{1/2}(e)}r^p\dd$,
which proves the estimate.
\end{proof}

\begin{proposition}[Local estimate on a set of small measure]
\label{prop:local-small}
Let $u\in V_{\mathrm{loc}}\setminus\{0\}$ be a weak eigenfunction
with eigenvalue $\Lambda$, and let $e\in\R^N$ be a unit vector.
There exists $C_p^{\mathrm{loc}}<\infty$, depending only on $p$,
such that
\begin{equation}\label{eq:local-small}
 C_p^{\mathrm{loc}}\Lambda S_{\mathrm{loc}}^p
 |A_{3/4}(e)|^{\nu_{\mathrm{loc}}}<1
\end{equation}
implies $K=0$ and $e\cdot u\geq|u|/2$ almost everywhere.
\end{proposition}
\begin{proof}
Set $r=|u|$, $z=Z_e(u)$ and
\[
 E=\int_\Om\eta(\theta)^m|Du|^p\dd,\qquad
 M=\int_\Om\eta(\theta)^m r^p\dd,
\]
with both integrands defined to be zero when $u=0$.
Set $G=\eta'(\theta)(e\cdot T)$ on $U$ and $G=0$ elsewhere.
Then $|G|\leq6|T|$, and the chain rule for Lipschitz
compositions gives
\begin{align*}
 D\Phi(u)=\eta^m Du+m\eta^{m-1}\sigma\otimes G, \qquad
 Dz=\eta^\alpha Dr+\alpha\eta^{\alpha-1}G
\end{align*}
on $U$, while both derivatives vanish almost everywhere
on $\{u=0\}$.
Testing with $\Phi(u)$ yields
\[
 E+m\int_\Om|Du|^{p-2}\eta^{m-1}Dr\cdot G\dd
 =\Lambda M.
\]
The quadratic Young inequality and $m\geq2$ give
\begin{align*}
 m|Du|^{p-2}\eta^{m-1}|Dr|\,|G|
 &\leq\tfrac12\eta^m|Du|^p+18m^2k,\qquad
 E\leq2\Lambda M+36m^2K.
\end{align*}
Moreover,
\[
 \int_\Om|Dz|^p\dd
 \leq2^{p-1}
 \biggl(E+\alpha^p\int_\Om\eta^{m-p}|G|^p\dd\biggr).
\]
If $p\geq2$, then $m=p$ and $|T|^p\leq k$.
If $1<p<2$, then $m=2$ and
\begin{align*}
 \eta^{2-p}|T|^p
 &=k^{p/2}(\eta^2|Du|^p)^{(2-p)/2},\quad
 \int_\Om\eta^{2-p}|G|^p\dd
 \leq6^pK^{p/2}E^{(2-p)/2}
 \leq6^p(K+E).
\end{align*}
Thus $\mathcal E_{\mathrm{loc}}(z)\leq C_p(E+K)$
in both ranges.
Lemma~\ref{lem:local-id} and $\eta=1$ on $A_{1/2}(e)$
give $K\leq90\Lambda M$, hence
$\mathcal E_{\mathrm{loc}}(z)\leq C_p^{\mathrm{loc}}\Lambda M$.
Since $z=0$ outside $A_{3/4}(e)$ and $\lVert z\rVert_p^p=M$,
\eqref{eq:sob} gives
\begin{align*}
 M&\leq S_{\mathrm{loc}}^p
 |A_{3/4}(e)|^{\nu_{\mathrm{loc}}}
 \mathcal E_{\mathrm{loc}}(z)
 \leq C_p^{\mathrm{loc}}\Lambda S_{\mathrm{loc}}^p
 |A_{3/4}(e)|^{\nu_{\mathrm{loc}}}M.
\end{align*}
Condition \eqref{eq:local-small} implies $M=K=0$
and therefore the cone inequality.
One admissible explicit choice is
$C_p^{\mathrm{loc}}=2^{p-1}(1+(6m/p)^p)(92+3240m^2)$.
\end{proof}

\begin{proposition}[Local rigidity in a strict cone]
\label{prop:local-cone}
Let $\Om$ be connected, and let
$u\in V_{\mathrm{loc}}\setminus\{0\}$ be a weak eigenfunction
with eigenvalue $\Lambda$.
If, for some unit vector $e\in\R^N$ and some $\gamma>0$,
we have $e\cdot u\geq\gamma|u|$ almost everywhere in $\Om$,
then $u=e_*|u|$ for a constant unit vector $e_*$
and $\Lambda=\lambda_{\mathrm{loc}}$.
\end{proposition}
\begin{proof}
We may take $0<\gamma\leq1$.
The first identity in \eqref{eq:local-id} gives $K=0$,
since $\theta\geq\gamma$ on $U$.
Thus $T=0$, $Du=\sigma\otimes Dr$ and $Dw=\theta Dr$,
where $w=e\cdot u$.
Set $\beta=\theta^{2-p}$ on $U$ and $\beta=1$ elsewhere.
This function is bounded above and below by positive constants
depending on $p,\gamma$.
Projecting \eqref{eq:weak} onto $e$ gives
\[
 \int_\Om\beta|Dw|^{p-2}Dw\cdot D\varphi\dd
 =\Lambda\int_\Om\beta w^{p-1}\varphi\dd.
\]
Indeed, on $U$, we have $|Du|=|Dr|$, $|Dw|=\theta|Dr|$
and $w=\theta r$, while the flux and the integrand on the right
vanish almost everywhere outside $U$.
Lemma~\ref{lem:log} gives $w>0$, hence $r>0$,
almost everywhere, and
$Dr/r=Dw/w\in L^p_{\mathrm{loc}}$.
For the Lipschitz compositions
$\sigma_\varepsilon=u/(r+\varepsilon)$, we have
\[
 D\sigma_\varepsilon
 =\frac{\varepsilon}{(r+\varepsilon)^2}\sigma\otimes Dr,
 \qquad
 |D\sigma_\varepsilon|\leq\tfrac14|Dr|/r.
\]
By dominated convergence,
$D\sigma_\varepsilon\to0$ locally in $L^p$,
while $\sigma_\varepsilon\to\sigma$ locally in $L^p$.
Thus $\sigma\in W^{1,p}_{\mathrm{loc}}$ and $D\sigma=0$.
Connectedness implies $\sigma=e_*$ almost everywhere in $\Om$.
Projection onto $e_*$ makes $r$ a nonnegative scalar weak
eigenfunction.
Lemma~\ref{lem:scalar} yields $\Lambda=\lambda_{\mathrm{loc}}$.
\end{proof}

\section{Fractional angular estimate}

For a pair of points, write $a=u(x)=r_x\sigma_x$,
$b=u(y)=r_y\sigma_y$ and $d=|a-b|$.
When both radii are positive, set
\[
 \kappa_0=r_xr_y(1-\sigma_x\cdot\sigma_y),
 \qquad
 \kappa=d^{p-2}\kappa_0,
 \qquad
 K=\iint\kappa\dmu.
\]
Set $\kappa_0=\kappa=0$ if either radius is zero,
and $\kappa=0$ when $d=0$.
Since $d^2=(r_x-r_y)^2+2\kappa_0$, we have
$0\leq\kappa\leq d^p/2$, also for $p<2$.

\begin{lemma}[Fractional angular identities]\label{lem:frac-id}
Every fractional weak eigenfunction satisfies
\[
 \iint_{U\times U}(\theta_x+\theta_y)\kappa\dmu=0,\qquad
 K\leq45\Lambda\int_{A_{1/2}(e)}r^p\dd.
\]
\end{lemma}
\begin{proof}
The algebraic identity
\[
 (a-b)\cdot(F_e(a)-F_e(b))
 =-\kappa_0(\theta_x+\theta_y)
\]
and testing with $F_e(u)$ yield the first assertion.
For the second, set $h_x=(b_0-\theta_x)^+$,
$h_y=(b_0-\theta_y)^+$, where $b_0=1/2$, and
$f(Z)=(b_0|Z|-e\cdot Z)^+$.
When a radius is zero, set the corresponding $h=0$;
also put $q^-=\max\{-q,0\}$.
Direct calculation gives
\begin{align*}
 &(a-b)\cdot
   (\nabla\Psi_{b_0}(a)-\nabla\Psi_{b_0}(b))=(f(a)-f(b))^2+b_0\kappa_0(h_x+h_y)\\
 &\qquad\quad
   +r_xr_y\bigl((b_0-\theta_x)^-h_y
               +(b_0-\theta_y)^-h_x\bigr)
 \geq b_0\kappa_0(h_x+h_y).
\end{align*}
The identities remain valid when a radius vanishes,
with the corresponding products interpreted as zero.
Testing with $\nabla\Psi_{b_0}(u)$ gives
\[
 b_0\iint(h_x+h_y)\kappa\dmu
 \leq\Lambda\int_\Om r^{p-2}f(u)^2\dd.
\]
Let $B\subset U\times U$ be the set where $\theta_x+\theta_y<1/2$.
The first identity and $|\theta_x+\theta_y|\leq2$ give
$\iint_B\kappa\dmu\geq K/5$.
Since $h_x+h_y\geq1-\theta_x-\theta_y>1/2$ on $B$,
we obtain 
\[
K/20\leq(9/4)\Lambda\int_{A_{1/2}(e)}r^p\dd,
\]
proving the claim.
\end{proof}

\begin{lemma}[Cutoff estimate for two points]\label{lem:pair}
For the maps in \eqref{eq:maps}, there exists $C_p<\infty$,
independent of $N$, such that
\begin{equation}\label{eq:pair}
 |Z_e(a)-Z_e(b)|^p
 \leq C_p|a-b|^{p-2}
 \bigl((a-b)\cdot(\Phi(a)-\Phi(b))+D_p\kappa_0\bigr),
\end{equation}
where $D_p=\tfrac12m^2L^2+2$.
The right side is nonnegative and is defined to be zero when $a=b$.
\end{lemma}
\begin{proof}
For $a=b$, the inequality is trivial under the stated convention.
If either radius is zero, it holds with constant one.
Otherwise, write $a=r\sigma$, $b=t\tau$, with $r\geq t>0$,
and set
\begin{align*}
 H=\eta(e\cdot\sigma),\enspace
 J=\eta(e\cdot\tau),\enspace v=|\sigma-\tau|,
 \enspace\Delta=r-t,\enspace d=|a-b|,\enspace
 A=rH^{m/2}-tJ^{m/2}.
\end{align*}
Then $d^2=\Delta^2+rtv^2$, $\kappa_0=rtv^2/2$
and $|H-J|\leq Lv$.
For $Q=(a-b)\cdot(\Phi(a)-\Phi(b))$,
completing the square gives
\[
 Q=A^2+rt\bigl((1-\sigma\cdot\tau)(H^m+J^m)
                    -(H^{m/2}-J^{m/2})^2\bigr).
\]
Since $m/2\geq1$, the bound
$|H^{m/2}-J^{m/2}|\leq(mL/2)v$ implies
\begin{equation}\label{eq:Q}
 Q\geq A^2-\tfrac12m^2L^2\kappa_0,\qquad
 A^2+rtv^2\leq Q+D_p\kappa_0.
\end{equation}
It remains to prove
\begin{equation}\label{eq:pair-mid}
 |rH^\alpha-tJ^\alpha|^p
 \leq C_p d^{p-2}(A^2+rtv^2).
\end{equation}
If $p\geq2$, then $m=p$, $\alpha=1$ and
\[
 |rH-tJ|^p
 \leq2^{p-1}(H^p\Delta^p+t^pL^pv^p).
\]
Using $\Delta\leq d$, $tv\leq d$ and
$H^{p/2}\Delta=A-t(H^{p/2}-J^{p/2})$, we obtain
\begin{align*}
 H^p\Delta^p
 &\leq d^{p-2}\bigl(2A^2+2t^2(pL/2)^2v^2\bigr),
 \qquad
 t^pv^p
\leq d^{p-2}t^2v^2
 \leq d^{p-2}rtv^2.
\end{align*}
This proves \eqref{eq:pair-mid}.

If $1<p<2$, then $m=2$ and $\alpha=2/p$.
When $rtv^2\geq\Delta^2$, the Lipschitz bound for $Z_e$
and $d^2\leq2rtv^2$ immediately give \eqref{eq:pair-mid}.
Otherwise, $\Delta>0$ and $1\leq d/\Delta<\sqrt2$.
The mean value theorem, $\max\{H,J\}\leq H+Lv$ and
$(H+Lv)^{2-p}\leq H^{2-p}+(Lv)^{2-p}$ give
\[
 |rH^{2/p}-tJ^{2/p}|^p
 \leq C_p(H^2\Delta^p+t^pH^{2-p}v^p+t^pv^2).
\]
The three terms satisfy
\begin{align*}
 H^2\Delta^p
 &\leq C_p d^{p-2}(H\Delta)^2,\\
 t^pH^{2-p}v^p
 &=\Delta^{p-2}(H\Delta)^{2-p}(tv)^p
 \leq C_p d^{p-2}\bigl((H\Delta)^2+t^2v^2\bigr),\\
 t^pv^2
 &\leq2^{2-p}d^{p-2}rtv^2.
\end{align*}
The second line uses the weighted Young inequality;
the last uses $d\leq r+t\leq2r$ and $t\leq r$.
Finally, $H\Delta=A-t(H-J)$ gives
$(H\Delta)^2\leq2A^2+2L^2t^2v^2$.
Thus \eqref{eq:pair-mid} also holds in the singular range.
Combining it with \eqref{eq:Q} proves the result.
\end{proof}

\begin{proposition}[Fractional estimate on a set of small measure]
\label{prop:frac-small}
Let $u\in V_s\setminus\{0\}$ be a weak eigenfunction
with eigenvalue $\Lambda$, and let $e\in\R^N$ be a unit vector.
There exists $C_p^s<\infty$, depending only on $p$, such that
\[
 C_p^s\Lambda S_s^p|A_{3/4}(e)|^{\nu_s}<1
\]
implies $u=e_*|u|$ for a constant unit vector $e_*$,
$e\cdot u\geq|u|/2$ almost everywhere and $\Lambda=\lambda_s$.
\end{proposition}
\begin{proof}
Set $r=|u|$, $z=Z_e(u)$ and
$M=\int_\Om r^p\eta(\theta)^m\dd=\lVert z\rVert_p^p$,
with the integrand defined to be zero when $u=0$.
Testing with $\Phi(u)$ and integrating \eqref{eq:pair} give
$[z]_{s,p}^p\leq C_p\Lambda M+C_pD_pK$.
All weighted products are integrable by the Lipschitz continuity
of $\Phi$ and $\kappa\leq|u(x)-u(y)|^p/2$.
Lemma~\ref{lem:frac-id} gives $K\leq45\Lambda M$, hence
$[z]_{s,p}^p\leq C_p^s\Lambda M$,
where $C_p^s=C_p(1+45D_p)$.
Since $z=0$ outside $A_{3/4}(e)$, \eqref{eq:sob} yields
\[
 M\leq C_p^s\Lambda S_s^p|A_{3/4}(e)|^{\nu_s}M.
\]
Thus $M=K=0$, which implies the cone inequality.
Strict positivity of the kernel and $K=0$ give
$\sigma_x=\sigma_y$ for almost every pair in $U\times U$.
If the function values differ, this follows from $\kappa=0$;
if they coincide, the equality is automatic.
Fubini's theorem gives $\sigma=e_*$ almost everywhere on $U$,
without any connectedness assumption on $\Om$.
Projection onto $e_*$ and Lemma~\ref{lem:scalar}
yield $\Lambda=\lambda_s$.
\end{proof}

\section{Completion of both isolation proofs}

\begin{proof}[Proof of Theorem~\ref{thm:gap}]
Fix one of the two problems, with $\Om$ connected in the local case.
If isolation failed, we could choose weak eigenvalues
$\Lambda_j>\lambda_a$ tending to $\lambda_a$ and eigenfunctions
$u_j$ normalised by $\lVert u_j\rVert_p=1$.
Testing gives $\mathcal E_a(u_j)=\Lambda_j$.
Weak compactness in $V_a$ and compactness in $L^p$ yield,
along a subsequence, $u_j\rightharpoonup u$ in $V_a$
and $u_j\to u$ in $L^p$, with $\lVert u\rVert_p=1$.
Lower semicontinuity and the Rayleigh inequality give
$\mathcal E_a(u)=\lambda_a$.

Set $\omega=|u|$.
This is a normalised scalar minimiser, hence a scalar eigenfunction,
positive almost everywhere by Lemmas~\ref{lem:log}
and~\ref{lem:frac-positive}.
In the local case, equality of the energies gives
$Du=(u/\omega)\otimes D\omega$, while Lemma~\ref{lem:log}
gives $D\omega/\omega\in L^p_{\mathrm{loc}}$.
The regularised quotient argument in the proof of
Proposition~\ref{prop:local-cone} implies that $u/\omega$ is constant.
In the fractional case, equality of the energies gives
$|u(x)-u(y)|=|\omega(x)-\omega(y)|$ for almost every pair,
and Fubini's theorem implies that the direction is constant.
Thus $u=e\omega$ for a constant unit vector $e$;
this is the known classification of minimisers~\cite{BM,HKL}.

Pass to a further subsequence for which $u_j\to e\omega$
almost everywhere.
Since $\omega>0$ almost everywhere, $u_j$ is eventually nonzero
and $e\cdot u_j/|u_j|\to1$ at almost every point.
Dominated convergence on $\Om$ then gives
$|A_{3/4,j}(e)|\to0$.
Since $\Lambda_j$ is bounded, the corresponding smallness condition
holds for all sufficiently large $j$.
In the local case, Propositions~\ref{prop:local-small}
and~\ref{prop:local-cone} give $\Lambda_j=\lambda_{\mathrm{loc}}$;
in the fractional case, Proposition~\ref{prop:frac-small}
gives $\Lambda_j=\lambda_s$.
Both conclusions contradict $\Lambda_j>\lambda_a$.
\end{proof}

\begin{proposition}[Quantitative angular separation]
\label{prop:separation}
Retain the assumptions of Theorem~\ref{thm:gap};
in particular, $\Om$ is connected in the local case.
For either problem and every $0<L_0<\infty$, any eigenfunction
with $\lambda_a<\Lambda\leq L_0$ satisfies
\[
 |A_{3/4}(e)|\geq
 (C_p^a L_0 S_a^p)^{-1/\nu_a}
\]
for every unit vector $e$.
The constants in this estimate are independent of the dimension
of the target space.
\end{proposition}
\begin{proof}
If the measure were smaller, the corresponding smallness condition
would hold since $\Lambda\leq L_0$.
Propositions~\ref{prop:local-small} and~\ref{prop:local-cone}
in the local case, and Proposition~\ref{prop:frac-small}
in the fractional case, would give $\Lambda=\lambda_a$,
contrary to the assumption $\Lambda>\lambda_a$.
\end{proof}

\begin{remark}[Fractional space defined by closure]\label{rem:closure}
All fractional statements remain valid if $V_s$ is replaced by
the closure of $C_c^\infty(\Om;\R^N)$ in $W^{s,p}(\R^n;\R^N)$
and $\lambda_s$ is defined in this space.
Lipschitz maps in the target space that vanish at the origin
preserve the closed space: approximate an element by smooth
compactly supported maps, apply the uniform fractional bound
to their compositions, and identify the limit in the weakly closed
space using $L^p$ convergence.
Each intermediate compactly supported composition can be mollified
within $\Om$.
The compactly supported test functions in the positivity proof
are admissible by the same mollification argument.
These arguments do not require this closure to coincide with
the space of functions vanishing outside the domain on arbitrary
open sets.
\end{remark}





\bibliographystyle{emss}
\bibliography{references}

@article {BF,
    AUTHOR = {Brasco, Lorenzo and Franzina, Giovanni},
     TITLE = {Convexity properties of {D}irichlet integrals and
              {P}icone-type inequalities},
   JOURNAL = {Kodai Math. J.},
  FJOURNAL = {Kodai Mathematical Journal},
    VOLUME = {37},
      YEAR = {2014},
    NUMBER = {3},
     PAGES = {769--799},
      ISSN = {0386-5991,1881-5472},
   MRCLASS = {47J10 (26D15 31C45 35A23 35B50 52A41)},
  MRNUMBER = {3273896},
MRREVIEWER = {Vicen\c tiu\ D.\ R\u adulescu},
       DOI = {10.2996/kmj/1414674621},
       URL = {https://doi.org/10.2996/kmj/1414674621},
}

@article {BP,
    AUTHOR = {Brasco, Lorenzo and Parini, Enea},
     TITLE = {The second eigenvalue of the fractional {$p$}-{L}aplacian},
   JOURNAL = {Adv. Calc. Var.},
  FJOURNAL = {Advances in Calculus of Variations},
    VOLUME = {9},
      YEAR = {2016},
    NUMBER = {4},
     PAGES = {323--355},
      ISSN = {1864-8258,1864-8266},
   MRCLASS = {35R11 (35P30 35R09 47J10)},
  MRNUMBER = {3552458},
MRREVIEWER = {Eduardo\ Colorado},
       DOI = {10.1515/acv-2015-0007},
       URL = {https://doi.org/10.1515/acv-2015-0007},
}

@article {BM,
    AUTHOR = {Brock, Friedemann and Man\'asevich, R.},
     TITLE = {On the {R}ayleigh quotient and the first eigenvalue for some
              vector-valued variational problems},
   JOURNAL = {Differential Integral Equations},
  FJOURNAL = {Differential and Integral Equations. An International Journal
              for Theory \& Applications},
    VOLUME = {20},
      YEAR = {2007},
    NUMBER = {4},
     PAGES = {429--443},
      ISSN = {0893-4983},
   MRCLASS = {35J50 (35J55 35J60 35P15 35P30 49R50)},
  MRNUMBER = {2307141},
MRREVIEWER = {Gabriella\ Bogn\'ar},
}

@article {DPQ,
    AUTHOR = {Del Pezzo, Leandro M. and Quaas, Alexander},
     TITLE = {A {H}opf's lemma and a strong minimum principle for the
              fractional {$p$}-{L}aplacian},
   JOURNAL = {J. Differential Equations},
  FJOURNAL = {Journal of Differential Equations},
    VOLUME = {263},
      YEAR = {2017},
    NUMBER = {1},
     PAGES = {765--778},
      ISSN = {0022-0396,1090-2732},
   MRCLASS = {35R11 (35B50 35D30)},
  MRNUMBER = {3631323},
       DOI = {10.1016/j.jde.2017.02.051},
       URL = {https://doi.org/10.1016/j.jde.2017.02.051},
}

@article {DPV,
    AUTHOR = {Di Nezza, Eleonora and Palatucci, Giampiero and Valdinoci,
              Enrico},
     TITLE = {Hitchhiker's guide to the fractional {S}obolev spaces},
   JOURNAL = {Bull. Sci. Math.},
  FJOURNAL = {Bulletin des Sciences Math\'ematiques},
    VOLUME = {136},
      YEAR = {2012},
    NUMBER = {5},
     PAGES = {521--573},
      ISSN = {0007-4497,1952-4773},
   MRCLASS = {46E35 (35A23 35S05 35S30)},
  MRNUMBER = {2944369},
MRREVIEWER = {Lanzhe\ Liu},
       DOI = {10.1016/j.bulsci.2011.12.004},
       URL = {https://doi.org/10.1016/j.bulsci.2011.12.004},
}

@article {FP,
    AUTHOR = {Franzina, Giovanni and Palatucci, Giampiero},
     TITLE = {Fractional {$p$}-eigenvalues},
   JOURNAL = {Riv. Math. Univ. Parma (N.S.)},
  FJOURNAL = {Rivista di Matematica della Universit\`a{} di Parma. New
              Series. A Journal of Pure and Applied Mathematics},
    VOLUME = {5},
      YEAR = {2014},
    NUMBER = {2},
     PAGES = {373--386},
      ISSN = {0035-6298,2284-2578},
   MRCLASS = {35R11 (35B45 35P30)},
  MRNUMBER = {3307955},
}

@article {HKL,
    AUTHOR = {Hynd, Ryan and Kawohl, Bernd and Lindqvist, Peter},
     TITLE = {On the uniqueness of eigenfunctions for the vectorial
              {$p$}-{L}aplacian},
   JOURNAL = {Arch. Math. (Basel)},
  FJOURNAL = {Archiv der Mathematik},
    VOLUME = {121},
      YEAR = {2023},
    NUMBER = {5--6},
     PAGES = {745--755},
      ISSN = {0003-889X,1420-8938},
   MRCLASS = {35P30 (35J30 35J92 47J30 49R05)},
  MRNUMBER = {4675126},
       DOI = {10.1007/s00013-023-01920-8},
       URL = {https://doi.org/10.1007/s00013-023-01920-8},
}

@article {IO,
    AUTHOR = {Idogawa, Tomoyuki and \^Otani, Mitsuharu},
     TITLE = {The first eigenvalues of some abstract elliptic operators},
   JOURNAL = {Funkcial. Ekvac.},
  FJOURNAL = {Funkcialaj Ekvacioj. Serio Internacia},
    VOLUME = {38},
      YEAR = {1995},
    NUMBER = {1},
     PAGES = {1--9},
      ISSN = {0532-8721},
   MRCLASS = {35J65 (47H12 47N20 49R05)},
  MRNUMBER = {1341732},
MRREVIEWER = {Erich\ Miersemann},
       DOI = {10.24546/0100499788},
       URL = {https://doi.org/10.24546/0100499788},
}

@article {KL,
    AUTHOR = {Kawohl, Bernd and Lindqvist, Peter},
     TITLE = {Positive eigenfunctions for the {$p$}-{L}aplace operator
              revisited},
   JOURNAL = {Analysis (Munich)},
  FJOURNAL = {Analysis. International Mathematical Journal of Analysis and
              its Applications},
    VOLUME = {26},
      YEAR = {2006},
    NUMBER = {4},
     PAGES = {545--550},
      ISSN = {0174-4747},
   MRCLASS = {35P30 (35J60 47J30 49R50)},
  MRNUMBER = {2329592},
       DOI = {10.1524/anly.2006.26.4.545},
       URL = {https://doi.org/10.1524/anly.2006.26.4.545},
}

@article {Lind,
    AUTHOR = {Lindqvist, Peter},
     TITLE = {On the equation {${\rm div}\,(|\nabla u|^{p-2}\nabla
              u)+\lambda|u|^{p-2}u=0$}},
   JOURNAL = {Proc. Amer. Math. Soc.},
  FJOURNAL = {Proceedings of the American Mathematical Society},
    VOLUME = {109},
      YEAR = {1990},
    NUMBER = {1},
     PAGES = {157--164},
      ISSN = {0002-9939,1088-6826},
   MRCLASS = {35J60 (35P05)},
  MRNUMBER = {1007505},
MRREVIEWER = {Juan\ J.\ Manfredi},
       DOI = {10.2307/2048375},
       URL = {https://doi.org/10.2307/2048375},
}







\end{document}